\documentclass[11pt,a4paper]{article}
\usepackage[T1]{fontenc}
\usepackage{lmodern,microtype}
\usepackage[hmargin=25mm,vmargin=24mm]{geometry}
\usepackage{amsmath,amssymb,amsthm,mathtools}
\usepackage[hidelinks]{hyperref}
\hypersetup{pdftitle={An improved upper bound for acute sets}}

\newtheorem{theorem}{Theorem}[section]
\newtheorem{lemma}[theorem]{Lemma}
\newtheorem{corollary}[theorem]{Corollary}
\newcommand{\R}{\mathbb R}
\newcommand{\E}{\mathbb E}
\newcommand{\Prob}{\mathbb P}
\newcommand{\Cov}{\operatorname{Cov}}
\newcommand{\conv}{\operatorname{conv}}
\newcommand{\ip}[2]{\langle #1,#2\rangle}
\newcommand{\norm}[1]{\lVert #1\rVert}
\newcommand{\ind}{\mathbf 1}
\newcommand{\ipzero}[2]{\langle #1,#2\rangle_0}
\newcommand{\normzero}[1]{\lVert #1\rVert_0}
\newcommand{\dualnorm}[1]{\lVert #1\rVert_{0,*}}
\allowdisplaybreaks[1]

\title{An improved upper bound for acute sets}

\author{
 Bal\'azs Gerencs\'er%
 \thanks{Supported by the National Research, Development
 and Innovation Office (NRDI; grant KKP 137490).}
 \qquad
 Viktor Harangi%
 \thanks{Supported by the National Research, Development
 and Innovation Office (NRDI; grant KKP 138270).}
 \\[0.5em]
 \small HUN-REN Alfr\'ed R\'enyi Institute of Mathematics,
 Budapest, Hungary
 \\
 \small ELTE E\"otv\"os Lor\'and University, Budapest, Hungary
 \\[0.5em]
 \small\texttt{gerencser.balazs@renyi.hu},
 \quad\texttt{harangi@renyi.hu}
}
\date{}

\begin{document}
\maketitle

\begin{abstract}
What is the largest cardinality of a set of points in $\R^d$ determining only acute angles? For $d\ge4$, the upper bound $2^d-1$ following from Danzer and Gr\"unbaum's 1962 theorem has remained unimproved for over sixty years. This paper proves the upper bound
\[ 2^d\left(1-\frac{c}{d \log(d+1)} \right) \]
for an absolute constant $c>0$. 

Our proof establishes a quantitative stability property of
the original packing argument of Danzer and Gr\"unbaum:
sets that come sufficiently close to attaining their bound
must be both approximately centrally symmetric and well
spread in every direction. We show that these two properties
are incompatible with strict acuteness.

The proof was developed through a discussion with ChatGPT.
\end{abstract}

\section{Introduction}

A finite set $S\subset\R^d$ is \emph{acute} if every angle determined by three distinct points of $S$ is acute. Let $f(d)$ be the maximum cardinality of an acute set in $\R^d$. For \emph{nonobtuse} sets, where right angles are also allowed, Danzer and Gr\"unbaum \cite{DG} proved in 1962 that the maximum is $2^d$, attained only by the vertices of a rectangular box. In particular, $f(d)\le 2^d-1$ for $d\ge2$. The exact values are known in dimensions two and three: $f(2)=3$ and $f(3)=5$ (see Croft \cite{Croft} for the latter).

There has been considerable progress on the lower bound. Erd\H{o}s and F\"uredi \cite{EF} gave a probabilistic construction showing that $f(d)\ge c(2/\sqrt3)^d$. This was improved by Ackerman and Ben-Zwi \cite{AB}, Harangi \cite{Harangi} and Zakharov \cite{Zakharov}, followed by the construction of the present authors \cite{GH} of an acute set of size $2^{d-1}+1$ in every dimension $d\ge2$. Thus the best general bounds prior to this work were
\begin{equation}\label{eq:classical}
 2^{d-1}+1\le f(d)\le2^d-1 .
\end{equation}
See \cite{Story} for more on the history. Kupavskii and Zakharov \cite{KZ} study the variant in which the angles are required to be bounded away from $\pi/2$ by a fixed positive margin.

Our aim is to improve the upper bound in \eqref{eq:classical} in large dimensions. We prove the following.

\begin{theorem}\label{thm:main}
There exists an absolute constant $c>0$ such that, for every $d\ge2$,
\begin{equation}\label{eq:main}
 f(d)\le 2^d\left(1-\frac{c}{d\log(d+1)}\right).
\end{equation}
\end{theorem}

It remains an open problem whether there exists an absolute constant $c_0<1$ such that $f(d)\le c_0 2^d$.

\medskip
\noindent\textbf{The idea of the proof.}
Write $K=\conv S$ and $N=|S|$, and assume for simplicity that $K$ is full-dimensional. Danzer and Gr\"unbaum observed that the half-size copies $(p+K)/2$, $p\in S$, have disjoint interiors and are contained in $K$. Comparing volumes immediately gives $N\le2^d$.

What extra information can we extract if the uncovered part of $K$ is sufficiently small? We will obtain two consequences of the packing:
\begin{enumerate}
 \item Most points of $S$ have partners that are nearly opposite to them with respect to the centroid of $K$.
 \item The points of $S$ are well spread in every direction, when distances are measured on the natural scales given by the one-dimensional variances of the uniform distribution on $K$.
\end{enumerate}
Here is why these two properties cannot coexist in an acute set. If two distinct nondegenerate segments have the same midpoint, their four endpoints form a parallelogram (possibly degenerate), which cannot be acute. The following quantitative version of this observation is the key to our proof: if pairs of points of an acute set have midpoints lying in a small ball, then all their endpoints must lie in a thin slab. In other words, they have very little spread in some direction. We establish this geometric fact first, in Section~\ref{sec:geometry}.

The packing part of the proof has two ingredients. An interpolation between $K$ and $-K$ shows that the two packings by the translates $p-K$ and $K-p$ almost cover each other (Section~\ref{sec:packing}). The intersections of their tiles are centrally symmetric; summing the centroids of these intersections gives an identity relating the failure of opposite pairing to the uncovered regions (Section~\ref{sec:cells}). The original packing, in turn, gives the required spread of the vertices (Section~\ref{sec:spread}). A single application of the Cauchy--Schwarz inequality to the centroid identity then completes the proof in Section~\ref{sec:simple}.

\section{The geometric obstruction: pairs with nearby midpoints}\label{sec:geometry}

In this section we establish the geometric fact that distinguishes acute sets from general nonobtuse sets.

Acuteness and nonobtuseness are understood with respect to the usual Euclidean inner product. At the same time, we allow an arbitrary auxiliary norm $\normzero{\cdot}$ for measuring the size of vectors. Its dual norm, on linear functionals, is denoted by $\dualnorm{L}=\sup_{\normzero{x}\le1}|L(x)|$. This distinction is useful because the natural normalization for the packing need not preserve angles.

\begin{lemma}[Pairs with nearby midpoints]\label{lem:midpoints}
Let $S\subset\R^d$ be an acute set, where $d\ge2$. Consider any nonempty collection of pairs of its points, written as
\[
 c_i+u_i,\quad c_i-u_i,\qquad i=1,\dots,m.
\]
The pairs need not be disjoint, and the two points in a pair may coincide. If $\normzero{c_i}\le r$ for every $i$, then there exists a linear functional $L$ with $\dualnorm L=1$ such that
\begin{equation}\label{eq:slab}
 |L(c_i\pm u_i)|\le 5r\qquad\text{for all }i.
\end{equation}
\end{lemma}

\begin{proof}
If all the pairs are the same unordered pair $c_1\pm u_1$,
we can simply choose a dual-unit functional vanishing on
$u_1$ (using $d\ge2$), which gives \eqref{eq:slab}.
Two distinct unordered pairs cannot have the same midpoint:
an endpoint of the shorter segment would lie in the closed
ball having the longer segment as its diameter, contrary
to acuteness.

Thus the remainder of the argument works under the
assumptions that not all midpoints coincide and that $S$
is nonobtuse (rather than strictly acute).

For each pair define
\[
 \varphi_i(x)=\norm{x-c_i}^2-\norm{u_i}^2
             =\ip{x-c_i-u_i}{x-c_i+u_i},
\]
where the norm and inner product in this expression are Euclidean. By nonobtuseness, $\varphi_i(x)\ge0$ for every $x\in S$, and $\varphi_i$ vanishes at the two endpoints of pair $i$. Geometrically, this is Thales' theorem: no point of $S$ lies inside the ball with the two endpoints as a diameter.

Now consider two pairs. The function $\varphi_j-\varphi_i$ is affine: its quadratic terms cancel. It is nonnegative on the endpoints of pair $i$ and nonpositive on the endpoints of pair $j$. Its linear part is twice the functional
\[
 L_{ij}(x)=\ip{c_i-c_j}{x}.
\]
It follows that the smallest value of $L_{ij}$ on pair $i$ is at least the largest value on pair $j$, that is,
\[
 L_{ij}(c_i)-|L_{ij}(u_i)|
 \ge L_{ij}(c_j)+|L_{ij}(u_j)|.
\]
In particular,
\begin{equation}\label{eq:twopairs}
 |L_{ij}(u_i)|+|L_{ij}(u_j)|
 \le L_{ij}(c_i-c_j)
 \le 2r\dualnorm{L_{ij}}.
\end{equation}
For distinct midpoints, this means that the projections of the two segments onto the line joining their midpoints have disjoint interiors. If the midpoints are close, the projected segments must both be short.

To get a single direction that works for \emph{all} the pairs, choose $i,j$ for which $B=\dualnorm{L_{ij}}$ is largest. Since not all midpoints coincide, we have $B>0$. For any $k$,
\[
 L_{ij}=L_{ik}+L_{kj}.
\]
By \eqref{eq:twopairs}, applied to $(i,k)$ and $(k,j)$,
\[
 |L_{ij}(u_k)|\le |L_{ik}(u_k)|+|L_{kj}(u_k)|
 \le 2r\bigl(\dualnorm{L_{ik}}+\dualnorm{L_{kj}}\bigr)
 \le4rB.
\]
Thus $L=L_{ij}/B$ has dual norm one, and
\[
 |L(c_k\pm u_k)|\le |L(c_k)|+|L(u_k)|\le r+4r,
\]
as required.
\end{proof}

For $a>0$, let
\begin{equation}\label{eq:Sa}
 S_a=\{p\in S:\normzero{p+q}\le a\text{ for some }q\in S\}.
\end{equation}
We call the points in $S_a$ \emph{paired} at scale $a$. The origin will later be the centroid of $K$. Notice that pairing is a symmetric relation, but we neither require nor claim that the partner is unique.

\begin{corollary}[Approximately opposite partners lie in a slab]\label{cor:slab}
If $S\subset\R^d$ is acute and $d\ge2$, then for each $a>0$ there is a linear functional $L$ of dual norm one such that
\[
 S_a\subseteq\{x:|L(x)|\le 5a/2\}.
\]
\end{corollary}
\begin{proof}
If $S_a$ is empty there is nothing to prove. Otherwise apply Lemma~\ref{lem:midpoints} to all pairs $p,q\in S$ with $\normzero{p+q}\le a$. Their midpoints have auxiliary norm at most $a/2$, and the set of their endpoints is precisely $S_a$.
\end{proof}

This is the geometric obstruction we will use. For acute sets, approximately opposite pairs can exist in large numbers only at the expense of spread in some direction. The constant $5$ in the lemma is not important; the important point is that it does not depend on the dimension. The rest of the proof establishes that a nearly perfect packing forces both opposite pairing and spread.

\section{The packing argument and its reflected version}\label{sec:packing}

From now on let $S\subset\R^d$ be finite, $N=|S|$, and $K=\conv S$. We write $|C|$ for the volume of a measurable set $C\subset\R^d$. We may assume that $d\ge2$ and $K$ is full-dimensional: the classical packing argument in the affine hull gives $N\le2^{d-1}$ otherwise, and such sets already satisfy the claimed bound for a sufficiently small absolute constant.

For the packing and distributional estimates below, the only geometric assumption we use is that every pair of distinct points of $S$ is \emph{antipodal}: there exist parallel supporting hyperplanes of $K$, on opposite sides of $K$, passing through the two points. Every nonobtuse set has this property. Indeed, for $p\ne q$, nonobtuseness at $p$ and $q$ implies that
\[
 \ip{q-p}{p}\le \ip{q-p}{x}\le \ip{q-p}{q}
 \qquad(x\in S),
\]
and hence the inequalities hold on $K$. See \cite{MS} for more on antipodality.

\begin{lemma}[The basic packing property]\label{lem:packing}
If $C$ is any convex body with $C-C=K-K$, then the translates $p+C$, $p\in S$, have pairwise disjoint interiors.
\end{lemma}
\begin{proof}
By antipodality, every difference $p-q$ of distinct points of $S$ lies on the boundary of $K-K$: a functional maximized at $p$ and minimized at $q$ on $K$ is maximized at $p-q$ on $K-K$. On the other hand, if $p+C$ and $q+C$ had a common interior point, then $p-q$ would be a difference of two interior points of $C$, and would therefore lie in the interior of $C-C=K-K$.
\end{proof}

Taking $C=K$, we see that the half-size copies of $K$ at the points of $S$ give the packing
\begin{equation}\label{eq:D}
 D=\bigcup_{p\in S}\frac{p+K}{2}\subseteq K,
 \qquad |D|=\frac{N}{2^d}|K|.
\end{equation}
This is the original Danzer--Gr\"unbaum argument. Set
\[
 \varrho=\frac{N}{2^d},\qquad \delta=1-\varrho.
\]
Thus $\delta$ is the fraction of $K$ left uncovered by the packing, and our task is to bound $\delta$ from below.

We shall use the same packing property for two other families of translates. Taking $C=-K$ or $C=K$, respectively, gives two packings of the difference body $K-K$:
\[
 U=\bigcup_{p\in S}(p-K),\qquad -U=\bigcup_{q\in S}(K-q).
\]
Both have volume $N|K|$. We are interested in the fraction of the first packing not covered by the second:
\begin{equation}\label{eq:e}
 e=\frac{|U\setminus(-U)|}{N|K|}.
\end{equation}
Because $U$ and $-U$ both lie in $K-K$, we have
\begin{equation}\label{eq:overlap-bound}
 1+e=\frac{|U\cup(-U)|}{N|K|}\le\frac{|K-K|}{N|K|}.
\end{equation}

Why introduce these reflected packings? Their intersections encode pairs of points of $S$ in a particularly useful way, as we will see in Section~\ref{sec:cells}. We first need to know that if the original packing is nearly perfect, then these packings almost coincide as well. This follows by continuously interpolating between $K$ and $-K$ and applying the same packing property at dyadic values of the interpolation parameter.

\begin{lemma}[From the original packing to the reflected packings]\label{lem:dyadic}
For every integer $k\ge0$,
\begin{equation}\label{eq:dyadic}
 \log(1+e)\le (k+1)\log\frac1\varrho+d^2 2^{-k-1}.
\end{equation}
Consequently, if $\varrho\ge1/2$, then for an absolute constant $C$,
\begin{equation}\label{eq:eupper}
 e\le C\delta\log(d+1)+\frac1{d^2}.
\end{equation}
\end{lemma}

\begin{proof}
Let $K_t=(1-t)K+t(-K)$ for $0\le t\le1$, where the sum is a Minkowski sum, and write $V(t)=|K_t|$. These convex sets interpolate between $K_0=K$ and $K_1=-K$. Using the identity $aC+bC=(a+b)C$, valid for any convex set $C$ and nonnegative scalars $a,b$, we obtain 
\[
K_t-K_t=K-K
\quad \text{and} \quad 
K+K_t=2K_{t/2}.
\]
Therefore the translates $p+K_t$, $p\in S$, form a packing inside $K+K_t$. Comparing volumes gives
\begin{equation}\label{eq:halving}
 N V(t)\le2^d V(t/2),\qquad\text{or equivalently}\qquad
 \varrho V(t)\le V(t/2).
\end{equation}
Thus at each halving of $t$, the new volume is at least a fraction $\varrho$ of the preceding volume. Iterating from $t=1/2$ towards $t=0$, we find that, using \eqref{eq:overlap-bound}, 
\begin{equation}\label{eq:iterate}
 1+e \le \frac{|K-K|}{N|K|}
 =\frac{V(1/2)}{\varrho V(0)}
 \le\varrho^{-k-1}\frac{V(2^{-k-1})}{V(0)}.
\end{equation}

It remains to bound $V(t)/V(0)$ when $t$ is very small. We use the elementary fact that any compact convex set $K\subseteq\R^d$ with nonempty interior can be translated so that $-K\subseteq dK$. Here is a short proof. Take a simplex of maximal volume inside $K$, with vertices $v_0,\ldots,v_d$, and translate its centroid to the origin. Any $x\in K$ can be written as $x=\sum_i\lambda_i v_i$ with $\sum_i\lambda_i=1$. Since replacing $v_i$ by $x$ multiplies the volume by $|\lambda_i|$, maximality implies $\lambda_i\le1$. Using $\sum_i v_i=0$, we get
\[
 -\frac{x}{d}=\sum_{i=0}^d\frac{1-\lambda_i}{d}v_i\in K,
\]
where the coefficients are nonnegative and sum to one. This proves the fact.

Translating $K$ only translates each $K_t$, so it does not affect $V(t)$. In the above translation,
\[
 K_t\subseteq (1-t)K+tdK=(1+(d-1)t)K,
\]
and consequently $V(t)\le \exp(d^2t)V(0)$. Substituting into \eqref{eq:iterate} with $t=2^{-k-1}$ gives \eqref{eq:dyadic}.

Finally, since $0\le e\le1$ and $\varrho\ge1/2$, we have $\log(1+e)\ge e/2$ and $-\log\varrho\le2\delta$. Thus
\[
 e\le4(k+1)\delta+d^2 2^{-k}.
\]
Choosing $k=\lceil4\log_2(d+1)\rceil$ gives \eqref{eq:eupper}.
\end{proof}

The significance of this estimate is that the deficit of
the reflected packings is controlled by that of the original
packing, with a loss of only a logarithmic factor in the
dimension.

\section{A cancellation identity for the overlap cells}\label{sec:cells}

From now on, translate $S$ and its convex hull $K$ so that the centroid of $K$ is the origin. Let $\mu$ denote the normalized volume measure on $K$, so that $\mu(K)=1$. For every $p,q\in S$ define the overlap cell
\begin{equation}\label{eq:cells}
 C_{pq}=K\cap(p+q-K)
 \text{, and its relative volume } t_{pq}=\mu(C_{pq}).
\end{equation}
(It is convenient to think of the cells $C_{pq}$ and their measures $t_{pq}$ as arranged in an array, with $p$ indexing the rows and $q$ indexing the columns.)

To see where this definition comes from, take a point $x\in K$. The point $p-x$ belongs to the tile $p-K$ of $U$. It belongs also to the tile $K-q$ of $-U$ if and only if $x\in C_{pq}$. Thus the intersections of the tiles of the two reflected packings can be viewed as subsets of $K$.

The overlap cells have three important properties:
\begin{enumerate}
 \item The cells in row $p$ have disjoint interiors so they are disjoint up to sets of measure zero. This follows from the packing property of the tiles $q-K$.
 \item $C_{pq}=C_{qp}$, so the matrix $(t_{pq})$ is symmetric.
 \item Each cell is centrally symmetric about $(p+q)/2$, since the map $x\mapsto p+q-x$ interchanges the two bodies in \eqref{eq:cells}.
\end{enumerate}

Let $H_p$ be the part of $K$ not covered by the cells in row $p$, and let $h_p$ be its relative volume:
\begin{equation}\label{eq:holes}
 H_p=K\setminus\bigcup_{q\in S}C_{pq},\qquad h_p=\mu(H_p).
\end{equation}
The first property gives $\sum_q t_{pq}=1-h_p$. Furthermore, recall that $(p-K)\cap(K-q)=p-C_{pq}$, so
\[
 U\cap(-U)=\bigcup_{p,q\in S}(p-C_{pq}),
 \qquad
 U\setminus(-U)=\bigcup_{p\in S}(p-H_p).
\]
Since these unions are disjoint up to sets of measure zero,
we obtain
\begin{equation}\label{eq:eh}
 e=\frac{|U\setminus(-U)|}{N|K|}
   =\frac1N\sum_{p\in S}h_p.
\end{equation}

\begin{lemma}[Centroid cancellation]\label{lem:centroid}
For every $p\in S$,
\begin{equation}\label{eq:row}
 \sum_{q\in S}t_{pq}(p+q)=-2\int_{H_p}x\,d\mu(x).
\end{equation}
In particular, for any inner product $\langle\cdot,\cdot\rangle_0$ and its associated norm,
\begin{equation}\label{eq:cancellation}
 \frac1N\sum_{p,q\in S}t_{pq}\normzero{p+q}^2
 =-\frac4N\sum_{p\in S}\int_{H_p}\ipzero{p}{x}\,d\mu(x).
\end{equation}
\end{lemma}

\begin{proof}
The integral of $x$ over a cell $C_{pq}$ is $t_{pq}(p+q)/2$, by central symmetry. Summing over the row and including the uncovered region must give $\int_Kx\,d\mu(x)=0$. This is precisely \eqref{eq:row}.

Now take the inner product of \eqref{eq:row} with $p$ and sum over $p$. Since $t_{pq}=t_{qp}$,
\[
 \sum_{p,q}t_{pq}\ipzero{p}{p+q}
 =\frac12\sum_{p,q}t_{pq}\ipzero{p+q}{p+q}.
\]
This yields \eqref{eq:cancellation}.
\end{proof}

\medskip
\noindent\textbf{The equality case.}
Later we will bound the right-hand side of \eqref{eq:cancellation} to conclude that the left-hand side is small. Here we briefly examine the case when the packing is perfect. If $\varrho=1$, then $e=0$ by letting $k\to\infty$ in \eqref{eq:dyadic}. The right-hand side of \eqref{eq:cancellation} vanishes, and every term on its left-hand side is nonnegative. It follows that $t_{pq}>0$ implies $p+q=0$. Each row has total mass one, so every point $p\in S$ has its opposite $-p\in S$.

This gives a direct explanation for the central symmetry of an extremal set, without needing the full characterization of the equality case of the Danzer--Gr\"unbaum theorem. The weighted average of the cell centroids must be the origin in every row. The symmetry of the overlap matrix allows us to combine these identities into a sum of squares. When the packing is nearly perfect, the uncovered regions on the right-hand side of \eqref{eq:cancellation} are small, so the same reasoning should force most points to have approximately opposite partners. We will make this precise after examining the distribution of the points of $S$.

\section{A nearly perfect packing forces spread}\label{sec:spread}

Let $P$ and $X$ be independent uniformly chosen points of $S$
and $K$, respectively. Recall that $K$ has been translated
so that its centroid is the origin; thus $\E X=0$.
By \eqref{eq:D}, the random point
\begin{equation}\label{eq:Y}
 Y=\frac{P+X}{2}
\end{equation}
is uniform on $D$. This simple observation is the link between
the distribution of the vertices and that of the convex body.

It is convenient to use the covariance matrix $\Sigma=\Cov(X)$
to measure lengths. Since $K$ is full-dimensional, $\Sigma$
is positive definite. Define the auxiliary inner product
and norm by
\[
 \ipzero{x}{y}=x^{\mathsf T}\Sigma^{-1}y,
 \qquad \normzero{x}^2=\ipzero{x}{x}.
\]
We emphasize that we are not changing the inner product used
to determine acuteness. We are only choosing a convenient
unit of measurement in each direction, as permitted in
Lemma~\ref{lem:midpoints}.

The advantage of this normalization is that every linear
functional $L$ with $\dualnorm L=1$ satisfies
\begin{equation}\label{eq:normal}
 \E L(X)=0,\qquad \E L(X)^2=1.
\end{equation}
Indeed, writing $L(x)=\ipzero{v}{x}$, we have
$\dualnorm L=\normzero v$ and
$\E L(X)^2=\normzero v^2$.

We first use the convexity of $K$ to show that the normalization $\E L(X)^2=1$ implies that $\E|L(X)|$ is bounded away from zero.

\begin{lemma}[One-dimensional marginals]\label{lem:marginals}
There exists an absolute constant $b_1>0$ such that $\E|L(X)|\ge b_1$ for every dual-unit functional $L$.
\end{lemma}

\begin{proof}
Write $\xi=L(X)$ and $m=\E|\xi|$. The tail function $g(t)=\Prob(\xi>t)$ is log-concave.
Indeed, writing $A_s=\{x\in K:L(x)>s\}$, convexity gives
\[
 (1-\lambda)A_s+\lambda A_t
 \subseteq A_{(1-\lambda)s+\lambda t}
 \qquad(0\le\lambda\le1).
\]
The Brunn--Minkowski inequality (see, e.g., \cite{Schneider}) therefore implies that $g^{1/d}$ is concave wherever $g$ is positive, and hence $g$ is log-concave. The same holds for the upper tail of $-\xi$.

By Markov's inequality, $g(4m)\le1/4$ and $g(-4m)\ge3/4$. Log-concavity therefore gives, for $t\ge4m$,
\[
 g(t)\le\frac14\,3^{-(t-4m)/(8m)}.
\]
Applying the same argument to $-\xi$, we get $\Prob(|\xi|>t)\le C\exp(-ct/m)$ for absolute constants $c,C>0$. Integrating this bound gives
\[
 1=\E\xi^2=\int_0^\infty 2t\Prob(|\xi|>t)\,dt\le C' m^2.
\]
Thus $m\ge1/\sqrt{C'}$, as required.
\end{proof}

\begin{lemma}[Spread of the vertices]\label{lem:spread}
There are absolute constants $\delta_0,b,\beta_0>0$ such that if $\delta\le\delta_0$, then for every dual-unit functional $L$,
\begin{equation}\label{eq:spread}
 \E|L(P)|\ge b,\qquad
 \E L(P)^2\le4,\qquad
 \Prob(|L(P)|>b/2)\ge\beta_0.
\end{equation}
Moreover,
\begin{equation}\label{eq:second}
 \E\normzero P^2\le4d.
\end{equation}
\end{lemma}

\begin{proof}
Fix a linear functional $L$ with $\E L(X)^2=1$. Write $A=L(P)$, $\xi=L(X)$ and $B=L(Y)$. We have $2B=A+\xi$. Since $Y$ is uniform on the subset $D$ of relative volume $\varrho$,
\[
 \E|B|=\frac1\varrho\int_D|L(x)|\,d\mu(x)
 \ge \E|\xi|-\int_{K\setminus D}|L(x)|\,d\mu(x)
 \ge\E|\xi|-\sqrt\delta.
\]
Here the last step is the Cauchy--Schwarz inequality, using \eqref{eq:normal} and $\mu(K\setminus D)=\delta$. 
Therefore, by the triangle inequality and the previous lemma,
\[
 \E|A|\ge2\E|B|-\E|\xi|\ge \E|\xi| -2\sqrt\delta \ge b_1-2\sqrt\delta .
\] 
Set $b=b_1/2$ and choose $\delta_0=\min\{1/5,b_1^2/16\}$.
Then $\E|A|\ge b$ whenever $\delta\le\delta_0$.

Since $2B=A+\xi$, and $A$ and $\xi$ are independent
with $\E\xi=0$ and $\E\xi^2=1$, we have
\[
 4\E B^2=\E A^2+\E\xi^2=\E A^2+1.
\]
On the other hand,
\[
 \E B^2=\frac1\varrho\int_D L(x)^2\,d\mu(x)
 \le\frac1\varrho.
\]
Consequently,
\[
 \E A^2=4\E B^2-1\le\frac4\varrho-1\le4,
\]
since $\varrho=1-\delta\ge4/5$. Summing this bound over the coordinate functionals of an orthonormal basis for the auxiliary inner product gives \eqref{eq:second}.

Finally, the lower bound on the first absolute moment and
the upper bound on the second moment together ensure that
a positive fraction of the probability mass of $A$ lies
away from zero. Indeed, the second moment bound prevents
a few exceptionally large values from accounting for the
entire first absolute moment.

To make this precise, put $\beta=\Prob(|A|>b/2)$.
Splitting the expectation according to whether $|A|$
exceeds $b/2$, we obtain
\[
 \E|A|
 =\E\bigl[|A|\mathbf{1}_{\{|A|\le b/2\}}\bigr]
 +\E\bigl[|A|\mathbf{1}_{\{|A|>b/2\}}\bigr].
\]
The first term is at most $b/2$, while the second term,
by the Cauchy--Schwarz inequality, is at most
\[
 (\E A^2)^{1/2}\sqrt{\Prob(|A|>b/2)}
 \le 2\sqrt{\beta}.
\]
Combining this with the lower bound on $\E|A|$, we get
\[
 b\le\E|A|\le b/2+2\sqrt{\beta}.
\]
Thus $\beta\ge b^2/16$, and we may take $\beta_0=b^2/16$.
\end{proof}

The probability bound in \eqref{eq:spread} is the form of spread we will use: no sufficiently thin slab through the centroid can contain almost all the vertices. Combining this with Corollary~\ref{cor:slab} gives a lower bound on the number of unpaired points of an acute set.

\begin{corollary}[Acute sets have many unpaired points]\label{cor:unpaired}
Fix $a=b/5$, where $b$ is the constant in Lemma~\ref{lem:spread}, and use the auxiliary norm defined above in \eqref{eq:Sa}. If $S$ is acute and $\delta\le\delta_0$, then
\begin{equation}\label{eq:unpaired}
 \beta:=\Prob(P\notin S_a)\ge\beta_0.
\end{equation}
\end{corollary}
\begin{proof}
By Corollary~\ref{cor:slab}, the paired points lie in a slab $|L(x)|\le 5a/2=b/2$ for some dual-unit $L$. By Lemma~\ref{lem:spread}, at least a fraction $\beta_0$ of the points lie outside this slab.
\end{proof}

\section{Approximate symmetry and proof of the main theorem}
\label{sec:simple}

We now return to the cancellation identity of
Section~\ref{sec:cells}.
It shows that a small packing deficit forces most points
of $S$ to have approximately opposite partners.
The following estimate holds for any antipodal set,
not just for acute sets.

\begin{lemma}[Approximate opposite pairing]\label{lem:pairing}
Let $S$ be an antipodal set with a full-dimensional convex
hull, and suppose $\delta\le\delta_0$, where $\delta_0$ is
as in Lemma~\ref{lem:spread}. Then for every $a>0$, using
the auxiliary norm of Section~\ref{sec:spread} in the
definition of $S_a$, we have
\begin{equation}\label{eq:pairing}
 \Prob(P\notin S_a)\le e+\frac{8\sqrt{de}}{a^2}.
\end{equation}
\end{lemma}

\begin{proof}
Consider the left-hand side of the cancellation identity
\eqref{eq:cancellation}:
\[
 T=\frac1N\sum_{p,q\in S}t_{pq}\normzero{p+q}^2.
\]
The identity can be written as
\[
 T=-4\E\bigl[\ipzero{P}{X}\ind_{\{X\in H_P\}}\bigr].
\]
The event $X\in H_P$ has probability $e$, by \eqref{eq:eh}.
For each fixed $p$, the choice of our auxiliary inner product
ensures that $\E\ipzero{p}{X}^2=\normzero p^2$.
Since $P$ and $X$ are independent, Lemma~\ref{lem:spread} gives
\[
 \E\ipzero{P}{X}^2=\E\normzero P^2\le4d.
\]
Consequently, by the Cauchy--Schwarz inequality,
\begin{equation}\label{eq:Tupper}
 T\le4\sqrt{\E\ipzero{P}{X}^2\,\Prob(X\in H_P)}
 \le8\sqrt{de}.
\end{equation}

On the other hand, if $p\notin S_a$, then $\normzero{p+q}>a$
for every $q\in S$. The total mass of row $p$ is $1-h_p$,
so by \eqref{eq:eh},
\begin{equation}\label{eq:Tlower}
 T\ge\frac{a^2}{N}\sum_{p\notin S_a}(1-h_p)
 \ge a^2\bigl(\Prob(P\notin S_a)-e\bigr).
\end{equation}
Combining \eqref{eq:Tupper} and \eqref{eq:Tlower} gives
\eqref{eq:pairing}.
\end{proof}

Together with Lemma~\ref{lem:dyadic}, this gives a quantitative
stability property of the original Danzer--Gr\"unbaum packing.
Indeed, along any sequence of antipodal sets for which
$\delta=o(1/(d\log(d+1)))$ as $d\to\infty$, we have $e=o(1/d)$.
Thus, for every fixed $a>0$, the fraction of unpaired points
at scale $a$ tends to zero.

For acute sets, however, Corollary~\ref{cor:unpaired} says just
the opposite: at a certain absolute scale $a$, a fixed positive
fraction of the points must remain unpaired. We now use this
contradiction to complete the proof.

\begin{proof}[Proof of Theorem~\ref{thm:main}]
As before, we may assume that $K$ is full-dimensional and that
$\delta\le\delta_0$. Fix $a=b/5$ as in Corollary~\ref{cor:unpaired}.
Combining that corollary with Lemma~\ref{lem:pairing}, we obtain
\[
 \beta_0\le\Prob(P\notin S_a)
 \le e+\frac{8\sqrt{de}}{a^2}
 \le\left(1+\frac8{a^2}\right)\sqrt{de},
\]
where the last inequality uses $0\le e\le1$.
Since $a$ and $\beta_0$ are absolute constants, it follows that
$e\ge c_1/d$ for an absolute constant $c_1>0$.

By Lemma~\ref{lem:dyadic},
\[
 \frac{c_1}{d}\le e\le C\delta\log(d+1)+\frac1{d^2}.
\]
For sufficiently large $d$, the last term can be absorbed into
the left-hand side, giving $\delta\ge c/(d\log(d+1))$.
Recall that $N=(1-\delta)2^d$, so this proves \eqref{eq:main}.
The remaining finite number of dimensions are covered by the
classical strict bound $f(d)\le2^d-1$, after decreasing $c$.
The cases excluded at the beginning of the proof (a
lower-dimensional $K$ or $\delta>\delta_0$) are also covered
by taking $c$ small enough.
\end{proof}

To summarize, a sufficiently small packing deficit forces both
approximate opposite pairing and spread in every direction.
For acute sets these requirements are incompatible: pairs with
nearly coincident midpoints must have their endpoints in a thin
slab. The two dimension-dependent losses in our proof come from
the dyadic interpolation and the Cauchy--Schwarz estimate
\eqref{eq:Tupper}, not from the geometric obstruction itself.

\end{document}